\documentclass[11pt,centertags,reqno,twoside]{amsart}
\usepackage{amssymb, graphicx}
\usepackage{mathptmx}
\usepackage[mathcal]{euscript}

\usepackage[english]{babel}

\DeclareSymbolFont{SY}{U}{psy}{m}{n}
\DeclareMathSymbol{\emptyset}{\mathord}{SY}{'306}

\allowdisplaybreaks

\numberwithin{equation}{section}

\newtheorem{theorem}{Theorem}
\newtheorem{corollary}[theorem]{Corollary}
\newtheorem{lemma}[theorem]{Lemma}

\theoremstyle{definition}
\newtheorem{definition}[theorem]{Definition}
\theoremstyle{remark}
\newtheorem{remark}[theorem]{Remark}

\begin{document}

\title[Uniqueness and two-sided local stability for partial inverse
spectral problems of perturbed linear operators]
{Uniqueness and two-sided local stability for partial inverse
spectral problems of perturbed linear operators}

\author[D. M. Polyakov]
{Dmitry M. Polyakov}

\address{Dmitry M. Polyakov\newline\hspace*{9mm} Southern Mathematical Institute, Vladikavkaz Scientific Center of
RAS\newline\hspace*{9mm}
Vladikavkaz, 53 Vatutin str., Russia\newline\hspace*{9mm}
Bashkir State Pedagogical University named after M. Akhmulla\newline\hspace*{9mm}
Ufa, 3a Oktyabrskoj rev. str., Russia}
\email{DmitryPolyakow@mail.ru}

.

\begin{abstract}
We study partial inverse spectral problems for abstract perturbed linear operators
in a Hilbert space. The unperturbed operator is self-adjoint, has a compact resolvent
and simple eigenvalues, while the perturbation is bounded and small in the operator norm.
Using the method of similar operators, we prove a general uniqueness theorem and obtain
two-sided local stability estimates with explicit constants. The results require
a spectral non-degeneracy condition imposed on the difference of two perturbations.
We show that this condition is
non-trivial (neither vacuous nor automatically satisfied) and analyze its role.
The abstract framework is illustrated by several classes of operators:
even-order differential operators with a multiplication potential, two constant
translations (delay and advance), homogeneous delay, integro-differential operators,
and the one-dimensional Dirac operator. In all these cases, the abstract theorem
yields concrete uniqueness and stability results, including for higher-order operators,
for which only isolated results were previously available. In particular, for
operators with two opposite-direction translations, the results appear to be the first ones of this kind.
\end{abstract}

\maketitle

\section{Introduction}

Inverse problems of spectral analysis are concerned with recovering the properties
of a signal or system from its observed spectrum. A classical physical illustration
is the recovery of bead masses and positions on a string from its vibration
frequencies (see~\cite{Cox}). Such problems also arise in various fields of science and
engineering, including geophysics, meteorology, physics, electronics, and other applications.

This paper is devoted to uniqueness theorems for partial inverse spectral problems
associated with different classes of differential operators. Such problems
consist in recovering the coefficients of a differential expression on some part
of the domain from spectral characteristics,
while the coefficients on the remaining part of the domain are known a priori or some
additional information about the operator is available. Usually, partial inverse problems
require less spectral data than complete inverse problems.

We now proceed to describe the known results for partial inverse problems. Note that
we do not aim to provide a survey of all results on partial inverse problems and
restrict ourselves to uniqueness theorems and stability for various classes
of operators. For a more complete history of the subject, we recommend the recent
excellent survey by Bondarenko \cite{Bondarenko23}. For a better understanding,
we also mention the basic classical results on complete inverse
problems. Historically, the main object of study here has been the spectral problem
for the Sturm--Liouville operator
$$
-y''(x)+q(x)y(x)=\lambda y(x), \qquad x\in (0, 1), \qquad
$$
where $\lambda$ is a spectral parameter. Borg \cite{Borg} proved that
the potential $q$ is uniquely determined by the two spectra
$\{\lambda_{n, j}\}_{n\geqslant 1}$ of this problem, corresponding to the
boundary conditions
$$
y(0)=y^{(j)}(1)=0,  \qquad j=0, 1.
$$
Subsequently, Gel'fand and Levitan \cite{Gelfand} proposed a constructive method for solving the
inverse Sturm--Liouville problem. These works initiated a large area of further
research on the inverse spectral problem for the Sturm--Liouville operator
(see~\cite{Marchenko}, \cite{Levitan}, \cite{Poschel}, \cite{Freiling},
\cite{Kravchenko}).

One of the first papers devoted to partial inverse spectral problems
was \cite{Hochstadt}, where Hochstadt and Lieberman established that if the potential
$q$ is known on a half-interval $(1/2, 1)$, then one spectrum
$\{\lambda_{n, 0}\}_{n\geqslant 1}$ suffices for the unique recovery
of $q$. Therefore, knowing the potential on part of the interval reduces the
spectral data required for reconstruction. This problem is called the Hochstadt--Lieberman
problem. Various generalizations of this problem were studied in \cite{Hald}, \cite{Simon},
\cite{Horvath}.

Subsequently, problems of Hochstadt--Lieberman type were considered for broad classes
of both ordinary differential operators and nonlocal operators. The works \cite{Freiling},
\cite{ButerinSat}, \cite{SatYilmaz}, \cite{ButerinJDE} are devoted to integro-differential
operators, and \cite{BondYurk}, \cite{DjuricVlad} to
functional-differential operators with a constant delay, and \cite{Djuric}
to those with a homogeneous delay. All these papers contain uniqueness theorems
for partial inverse problems, and some also address stability, which we discuss in
more detail in Section~\ref{polsec5}.

We note that all the papers cited above are concerned only with second-order operators.
Inverse problems for higher-order operators are significantly more difficult to study.
The systematic study of these problems was initiated by Yurko \cite{Yurko},
\cite{Yurko2000}. The most significant advances for ordinary differential
operators of arbitrary order were made in the works of Bondarenko et al.
We refer the reader to \cite{Bond25}, \cite{BondArx}, which give a detailed
account of the history of the subject and establish various Borg-type theorems for
different classes of higher-order operators.

Khachatryan \cite{Khachatryan} considered a two-term even-order operator with a
symmetric potential of small norm. He proved that under a certain condition
on the eigenvalues, one spectrum of the Dirichlet problem suffices for the recovery
of the potential.

Yurko \cite{Yurko2000} considered partial inverse problems for a general
differential operator of arbitrary order, which consist in recovering some
of the coefficients from the Weyl functions defined using suitable boundary conditions.
The remaining coefficients were assumed to be known a priori and integrable either
on a finite or on an infinite interval, while the unknown coefficients were supposed
to be piecewise analytic functions. The main research method in that paper was the
method of standard models.

Chen et al. \cite{Chen} proposed a method for recovering the real potential of a
two-term fourth-order operator from one spectrum, under certain conditions,
provided the potential is known on one half-interval.

In this paper we develop a new approach based on the method of similar operators
to investigate the partial inverse spectral problems for perturbed linear operators
in certain large classes. The main ideas of this method have been known for a long
time (see~\cite{Bask83}), but its most general and clearly presented form can be found
in \cite{BaskKrUsk}. This method is fundamentally based on constructing a
similarity transformation that maps the given operator to a block-diagonal matrix.
Most of the resulting blocks have a simple structure, significantly simplifying
their analysis and the computation of spectral estimates. This establishes
the method of similar operators as a highly efficient tool for
investigating the spectral properties of diverse classes of operators.
Previously it was used for spectral asymptotics, estimates of
spectral projections and equiconvergence of spectral decompositions,
and the asymptotic behavior of operator semigroups, for ordinary differential operators
and various nonlocal operators (see~\cite{Polyakov23}, \cite{BorPol25}, \cite{PolarX}).
However, we know of no works applying it to inverse spectral problems, and
in the present paper this is apparently done for the first time. The main advantage
of our approach is that it is applicable to a broad class of operators,
including higher-order ones, that satisfy only certain abstract
conditions (see Section~\ref{polsec5} for details).

We now introduce our main object of study. Let $H$ be a separable complex Hilbert
space and $B(H)$ be the Banach space of bounded linear operators acting in $H$.
Suppose that an operator $\mathcal{A}: D(\mathcal{A})\subset H\to H$ is a self-adjoint,
linear operator with compact resolvent and all the
eigenvalues of $\mathcal{A}$ are simple. The symbols $\sigma(\mathcal{A})$ and
$\rho(\mathcal{A})$ stand for the spectrum and the resolvent set of the operator
$\mathcal{A}$, respectively. Then
\begin{equation}\label{polspectrum}
\sigma(\mathcal{A})=\bigcup_{j\geqslant 0}\{\lambda_j\},
\end{equation}
where each $\lambda_j$ is a simple eigenvalue, and the corresponding eigenfunctions
$\{e_j\}_{j\geqslant 0}$ form an orthonormal basis in $H$. For every $j\geqslant 0$,
let $\mathcal{P}_j\in B(H)$ be the spectral Riesz projection corresponding to
$\{\lambda_j\}$. Then $\mathcal{A}\mathcal{P}_j=\lambda_j\mathcal{P}_j$,
$\mathcal{P}_jy=(y, e_j)e_j$ for all $y\in H$. In addition, we assume that
$\gamma=\inf_{n\ne j}|\lambda_n-\lambda_j|\geqslant 1$. Note that this
condition is technical. In particular, it holds automatically for the unperturbed
differential operators considered in this paper.

We perturb the operator $\mathcal{A}$ by some bounded operator $\mathcal{B}\in B(H)$.
Moreover, we suppose that
\begin{equation}\label{polnormB}
\|\mathcal{B}\|_{B(H)}\leqslant\varepsilon,
\end{equation}
where $\varepsilon>0$ is a small parameter. We specify the exact range of this
constant directly in the statement of the main result. Therefore, the main object
of our paper is the abstract operator~$\mathcal{A}-\mathcal{B}$.
Note that we do not assume this operator to be self-adjoint.

Usually, in the method of similar operators, the similarity transformation is constructed
in two stages. In the first one, the original operator
is transformed into an operator whose perturbation belongs to the Hilbert--Schmidt ideal.
In the second one, the resulting operator becomes an operator with a block-diagonal
structure. This construction is
typically the most technically difficult part and requires various modifications
of the method. The technique proposed in the present paper
allows one to use only one similarity transformation and to exploit the abstract
scheme of the method to full advantage.

Our main result is devoted to a partial inverse spectral problem for the operator
$\mathcal{A}-\mathcal{B}$.
Namely, under an additional condition on the perturbation $\mathcal{B}$,
we formulate a uniqueness theorem for recovery from one spectrum of
the operator $\mathcal{A}-\mathcal{B}$ (see Theorem~\ref{polthmain}). Moreover, we obtain a
two-sided local stability estimate with explicit constants for the partial inverse
spectral problem associated with the operator $\mathcal{A}-\mathcal{B}$.
This estimate is local in the ball
$\|\mathcal{B}\|_{B(H)}\leqslant\varepsilon$ and is stated in terms of one spectrum
of the operator $\mathcal{A}-\mathcal{B}$.
We also note that a fundamental point of our paper is that we do not require
any a priori specification of the perturbation
$\mathcal{B}$. Instead, we impose a certain condition on the perturbation,
which is sufficient for both uniqueness and local stability (see also
Theorem~\ref{polthmain}). The assumptions on $\mathcal{A}$ are satisfied by sufficiently
broad classes of higher-order differential and nonlocal operators.
This allows us to treat, within a single framework, classes of operators
for which such results were not available before.
In the last section, we present various examples and discuss the corresponding
results in detail.

The paper is organized as follows. In Section~\ref{polsec2}, we present
the main principles of the method of similar operators and formulate its basic
theorems. In Section~\ref{polsec3}, we perform the constructions necessary for
a direct implementation of the abstract scheme of the method and present the main
similarity theorem. In Section~\ref{polsec4}, we formulate
and prove the main result, which is devoted to the uniqueness theorem for the partial inverse
problem and to local stability for the abstract operator $\mathcal{A}-\mathcal{B}$.
Finally, in the last Section~\ref{polsec5}, we give concrete examples of various
classes of operators satisfying our main result.



\section{On the method of similar operators}\label{polsec2}

We now introduce the essential notions of the primary research method used in this
article. We do not aim to cover the method of similar operators. We
restrict ourselves only to the machinery needed in the sequel.
In this work, we follow the approach of \cite{BaskKrUsk},
where all the necessary proofs are provided.

We start with the basic definitions of the method of similar operators.
\begin{definition}
Linear operators $\mathcal{A}_m: D(\mathcal{A}_m)\subset H\to H$, $m=1, 2$,
are called similar if there exists a continuously invertible operator $\mathcal{U}\in B(H)$
such that
\[
\mathcal{A}_1\mathcal{U}x=\mathcal{U}\mathcal{A}_2x, \qquad x\in D(\mathcal{A}_2),
\qquad \mathcal{U}D(\mathcal{A}_2)=D(\mathcal{A}_1).
\]
The operator $\mathcal{U}$ is called the transformation operator from $\mathcal{A}_1$
to $\mathcal{A}_2$.
\end{definition}

Similar operators have identical spectral properties.
\begin{lemma}\label{pollh1}
Let $\mathcal{A}_m: D(\mathcal{A}_m)\subset H\to H$, $m=1, 2$, be two similar
operators and let $\mathcal{U}\in B(H)$ be the transformation operator between them.
Then $\sigma(\mathcal{A}_1)=\sigma(\mathcal{A}_2)$,
$\sigma_d(\mathcal{A}_1)=\sigma_d(\mathcal{A}_2)$, $\sigma_c(\mathcal{A}_1)
=\sigma_c(\mathcal{A}_2)$, and $\sigma_r(\mathcal{A}_1)=\sigma_r(\mathcal{A}_2)$,
where $\sigma$, $\sigma_d$, $\sigma_c$, and $\sigma_r$ are the spectrum,
the discrete, continuous, and residual spectra of the operators $\mathcal{A}_m$,
$m=1, 2$, respectively.
\end{lemma}

We introduce the main object of this section. As our unperturbed operator,
we consider an operator $\mathcal{A}: D(\mathcal{A})\subset H\to H$ that possesses
the properties described in the Introduction. We perturb this operator by some operator
$\mathcal{B}: D(\mathcal{B})\subset H\to H$ that is subordinate to $\mathcal{A}$.
Recall that the operator $\mathcal{B}$ is said to be subordinate to $\mathcal{A}$ if
$D(\mathcal{B})\supset D(\mathcal{A})$
and $\|\mathcal{B}\|_{\mathcal{A}}=\inf\{c>0: \|\mathcal{B}x\|\leqslant
c(\|x\|+\|\mathcal{A}x\|), x\in D(\mathcal{A})\}$ is finite. These operators
form a linear space $\mathfrak{L}_{\mathcal{A}}(H)$ with the norm $\|\cdot\|_{\mathcal{A}}$.
Note that in this section, the only condition imposed on $\mathcal{B}$ is that it
be subordinate to the operator $\mathcal{A}$.

The key concept of the method of similar operators is the notion of an admissible triplet.
\begin{definition}\label{poldef8}
Let $\mathfrak{U}$ be a linear subspace of $\mathfrak{L}_{\mathcal{A}}(H)$ and
let $J:\mathfrak{U}\to\mathfrak{U}$, $\Gamma:\mathfrak{U}\to B(H)$ be two linear operators.
The triplet $(\mathfrak{U}, J, \Gamma)$ is called admissible for the operator $\mathcal{A}$,
and $\mathfrak{U}$ is called the space of admissible perturbations
if the following conditions hold:

1) $\mathfrak{U}$ is a Banach space with norm $\|\cdot\|_*$, continuously embedded in
$\mathfrak{L}_{\mathcal{A}}(H)$;

2) $J$ and $\Gamma$ are bounded linear operators, and $J$ is a projection;

3) $(\Gamma\mathcal{X})D(\mathcal{A})\subset D(\mathcal{A})$ and the following
equalities hold:
\begin{equation}\label{poladA}
\mathcal{A}(\Gamma\mathcal{X})x-(\Gamma\mathcal{X})\mathcal{A}x
=(\mathcal{X}-J\mathcal{X})x, \qquad x\in D(\mathcal{A}), \qquad \mathcal{X}\in\mathfrak{U},
\end{equation}
and $\Gamma\mathcal{X}\in B(H)$ is the unique solution to the equation
$\mathcal{A}\mathcal{Y}-\mathcal{Y}\mathcal{A}=\mathcal{X}-J\mathcal{X}$
satisfying the condition $J\mathcal{Y}=0$;

4) both $\mathcal{X}\Gamma\mathcal{Y}$ and $(\Gamma\mathcal{X})\mathcal{Y}$ belong to
$\mathfrak{U}$ for any $\mathcal{X}$, $\mathcal{Y}\in\mathfrak{U}$, and there exists a
constant $\gamma>0$ such that
\[
\|\Gamma\|_*\leqslant\gamma, \quad
\max\{\|\mathcal{X}\Gamma\mathcal{Y}\|_*, \|(\Gamma\mathcal{X})\mathcal{Y}\|_*\}
\leqslant \gamma\|\mathcal{X}\|_*\|\mathcal{Y}\|_*;
\]

5) $J((\Gamma\mathcal{X})J\mathcal{Y})=0$ for all $\mathcal{X}$,
$\mathcal{Y}\in\mathfrak{U}$;

6) for any $\mathcal{X}\in\mathfrak{U}$ and $\varepsilon>0$, there exists
$\lambda_\varepsilon\in\rho(\mathcal{A})$ such that
$\|\mathcal{X}(\mathcal{A}-\lambda_\varepsilon I)^{-1}\|_{B(H)}<\varepsilon$.
\end{definition}

We proceed to the main abstract result of the method of similar operators.
We establish a similarity between the operator $\mathcal{A}-\mathcal{B}$ and
some operator with a simple block-diagonal structure. The role of the operators introduced
in Definition~\ref{poldef8} is as follows. The block-diagonal structure is obtained
via the operator $J$, and the transformation operator is constructed using
the operator $\Gamma$. The following result holds.
\begin{theorem}\label{polmainsim}
Assume that $(\mathfrak{U}, J, \Gamma)$ is an admissible triplet for the operator
$\mathcal{A}$ and the operator $\mathcal{B}$ belongs to $\mathfrak{U}$. If
\begin{equation}\label{polmaincond}
4\gamma\|J\|_*\|\mathcal{B}\|_*<1,
\end{equation}
then the operator $\mathcal{A}-\mathcal{B}$ is similar to the operator
$\mathcal{A}-J\mathcal{X}_*$, where $\mathcal{X}_*\in\mathfrak{U}$ is a solution
of the nonlinear equation
\begin{equation}\label{polbask13}
\mathcal{X}=\mathcal{B}\Gamma\mathcal{X}-(\Gamma\mathcal{X})(J\mathcal{X})+\mathcal{B}
=\Phi(\mathcal{X}).
\end{equation}
The map $\Phi:\mathfrak{U}\to\mathfrak{U}$ is a contraction and has a unique fixed point
$\mathcal{X}_*$ in the ball $\{\mathcal{X}\in\mathfrak{U}:
\|\mathcal{X}-\mathcal{B}\|_*\leqslant 3\|\mathcal{B}\|_*\}$,
which can be found by the method of simple iterations: $\mathcal{X}_0=0$,
$\mathcal{X}_1=\Phi(\mathcal{X}_0)=\mathcal{B}$, etc.
The similarity transformation from $\mathcal{A}-\mathcal{B}$ to
$\mathcal{A}-J\mathcal{X}_*$ is implemented
by the invertible operator $I+\Gamma\mathcal{X}_*\in B(H)$.
\end{theorem}

Note that the operator $\mathcal{A}-J\mathcal{X}_*$ has a block-diagonal structure,
and by Lemma~\ref{pollh1} we have
$\sigma(\mathcal{A}-\mathcal{B})=\sigma(\mathcal{A}-J\mathcal{X}_*)$.
We will make use of this below when proving the main results.

\section{Similarity transformation}\label{polsec3}

In this section we apply the scheme from Section~\ref{polsec2} to the operator
$\mathcal{A}-\mathcal{B}$ from the Introduction. Recall that we assume that the
operator $\mathcal{A}$ is a self-adjoint linear operator with compact resolvent and
its spectrum has the form \eqref{polspectrum}.
Moreover, we assume that $\gamma=\inf_{n\ne j}|\lambda_n-\lambda_j|\geqslant 1$.
This operator plays the role of the unperturbed one. Let the perturbation $\mathcal{B}$
be a bounded operator that satisfies the estimate \eqref{polnormB}, where
$0<\varepsilon<1/(12\pi)$. The exact choice of $\varepsilon$ is discussed in
Remark~\ref{polremeps} below.

A necessary and crucial step toward applying the method of similar operators
is the construction of an admissible triplet for the unperturbed operator $\mathcal{A}$.
As the space of admissible perturbations $\mathfrak{U}$, we take $B(H)$.
Further, we consider a bounded operator $\mathcal{X}: D(\mathcal{X})\subset H\to H$.
This operator is completely determined by its operator matrix. We
identify the operator with its matrix and denote both by the same symbol.
The entries of the matrix are the operators
$\mathcal{X}_{lj}=\mathcal{P}_l\mathcal{X}\mathcal{P}_j$, $l$,
$j\geqslant 0$. Recall that $\mathcal{P}_j$ is the spectral Riesz projection
corresponding to the spectral set $\{\lambda_j\}$, where $\lambda_j$,
$j\geqslant 0$, are the eigenvalues of the operator $\mathcal{A}$.
Now we define the operators $J$, $\Gamma: \mathfrak{U}\to\mathfrak{U}$ via their
operator matrices by the formulas
\begin{equation}\label{j}
(J\mathcal{X})_{lj}=\delta_{l-j}\mathcal{X}_{lj}, \quad l, j\geqslant 0, \quad
\mathcal{X}\in\mathfrak{U},
\end{equation}
\begin{equation}\label{gamma}
(\Gamma\mathcal{X})_{lj}=\frac{\mathcal{X}_{lj}}{\lambda_l-\lambda_j},
\qquad l\ne j, \qquad (\Gamma\mathcal{X})_{ll}=0, \qquad l, j\geqslant 0,
\qquad \mathcal{X}\in\mathfrak{U}.
\end{equation}
It follows from \cite[Lemma~3.4]{BaskKrUsk}, \cite[Theorem~1.6]{Bask83}, and
the assumptions on the operator $\mathcal{A}$ that these operators are well-defined
and bounded, that the operator $J$ is a projection, and that the following estimates hold
\begin{equation}\label{estJG}
\|J\|=1, \qquad \|\Gamma\|\leqslant\frac{\pi}{2\gamma}\leqslant \frac{\pi}{2}.
\end{equation}
Here and below, $\|J\|$ and $\|\Gamma\|$ denote the norms of these operators
in $B(B(H))$. Moreover, these operators satisfy the property
$J((\Gamma\mathcal{X})J\mathcal{Y})=0$ for all $\mathcal{X}$, $\mathcal{Y}\in B(H)$.

Thus, we have constructed a triplet $(B(H), J, \Gamma)$. According to
Definition~\ref{poldef8}, we now establish that it is an admissible triplet.
\begin{lemma}\label{pollh2}
The triplet $(B(H), J, \Gamma)$ is admissible.
\end{lemma}
\begin{proof}
In order to prove this lemma we need to verify the conditions of Definition~\ref{poldef8}.
Property~1) is immediate from the definition of $\mathfrak{U}=B(H)$.
Properties 2) and 5) follow from the definitions of $J$ and $\Gamma$ and
\cite[Lemma~3.4]{BaskKrUsk}. Property 6) holds by virtue of the properties of the
spectrum of operator $\mathcal{A}$, the discreteness of $\sigma(\mathcal{A})$, and the
boundedness of operator $\mathcal{X}$.

Now we prove Property~3). Let $x\in D(\mathcal{A})$ and $\mu\in\rho(\mathcal{A})$.
There exists $y\in H$ such that
\[
x=(\mathcal{A}-\mu I)^{-1}y=\sum_{j\geqslant 0}\frac{1}{\lambda_j-\mu}\mathcal{P}_jy,
\]
where $\mathcal{P}_j$, $j\geqslant 0$, are the spectral Riesz projections corresponding
to the spectral set $\{\lambda_j\}$. Then for $\mathcal{X}\in\mathfrak{U}$ we get
\begin{align*}
(\Gamma\mathcal{X})x &= (\Gamma\mathcal{X})(\mathcal{A}-\mu I)^{-1}y=
\sum\limits_{\substack{l, j\geqslant 0 \\ l\ne j}}
\frac{\mathcal{P}_l\mathcal{X}\mathcal{P}_jy}{(\lambda_l-\lambda_j)(\lambda_j-\mu)} \\
&= \sum\limits_{\substack{l, j\geqslant 0 \\ l\ne j}}
\frac{\mathcal{P}_l\mathcal{X}\mathcal{P}_jy}{(\lambda_l-\lambda_j)(\lambda_l-\mu)}+
\sum\limits_{\substack{l, j\geqslant 0 \\ l\ne j}}
\frac{\mathcal{P}_l\mathcal{X}\mathcal{P}_jy}{(\lambda_l-\mu)(\lambda_j-\mu)} \\
&= (\mathcal{A}-\mu I)^{-1}(\Gamma\mathcal{X})y+(\mathcal{A}-\mu I)^{-1}
(\mathcal{X}-J\mathcal{X})(\mathcal{A}-\mu I)^{-1}y \\
&= (\mathcal{A}-\mu I)^{-1}\Big((\Gamma\mathcal{X})y+(\mathcal{X}-J\mathcal{X})x\Big)
\in D(\mathcal{A}).
\end{align*}
Thus, $(\Gamma\mathcal{X})D(\mathcal{A})\subset D(\mathcal{A})$. Moreover,
these identities show that the matrices of the bounded operators
$(\Gamma\mathcal{X})(\mathcal{A}-\lambda I)^{-1}
-(\mathcal{A}-\lambda I)^{-1}(\Gamma\mathcal{X})$ and $(\mathcal{A}-\lambda
I)^{-1}(\mathcal{X}-J\mathcal{X})(\mathcal{A}-\lambda I)^{-1}$ coincide.
This implies the formula \eqref{poladA}. It follows from \eqref{j} and \eqref{gamma}
that the identity $J(\Gamma\mathcal{X})=0$ holds. Therefore, Property 3) is proved.

Now we verify Property~4). Assume that $\mathcal{X}$, $\mathcal{Y}\in B(H)$.
Using the estimates \eqref{estJG}, we obtain
\[
\|\mathcal{X}\Gamma\mathcal{Y}\|_{B(H)}\leqslant \|\mathcal{X}\|_{B(H)}
\|\Gamma\|\|\mathcal{Y}\|_{B(H)}\leqslant
\frac{\pi}{2}\|\mathcal{X}\|_{B(H)}\|\mathcal{Y}\|_{B(H)}.
\]
The same bound holds for $\|(\Gamma\mathcal{X})\mathcal{Y}\|_{B(H)}$.
Therefore, Property 4) is proved with constant $\pi/2$. Lemma~\ref{pollh2} is proved.
\end{proof}

Since we have constructed an admissible triplet, we can now perform the required
similarity transformation using Theorem~\ref{polmainsim}.
Recall that $\|\mathcal{B}\|_{B(H)}$ is sufficiently
small by the estimate \eqref{polnormB}, that is, our perturbation
belongs to a ball of radius $0<\varepsilon<1/(12\pi)$ in the space $B(H)$.
As we shall see in the following theorem, the required similarity transformation exists
even for a larger value of $\varepsilon$. However, in Section~\ref{polsec4} it will be
necessary to impose a stronger restriction on $\varepsilon$.
For this reason, we state the theorem directly in the form needed below.
\begin{theorem}\label{polthconc}
If $0<\varepsilon<1/(12\pi)$, then the operator $\mathcal{A}-\mathcal{B}$ is similar to
the operator $\mathcal{A}-J\mathcal{X}_*$, where $\mathcal{X}_*\in B(H)$ is a solution
of Equation \eqref{polbask13}. The similarity transformation from
$\mathcal{A}-\mathcal{B}$ to $\mathcal{A}-J\mathcal{X}_*$ is realized
by the invertible operator $I+\Gamma\mathcal{X}_*\in B(H)$.
\end{theorem}
\begin{proof}
In Lemma~\ref{pollh2}, we established that the triplet $(B(H), J, \Gamma)$ is admissible.
Then, to apply the abstract Theorem~\ref{polmainsim}, we need to verify the
inequality~\eqref{polmaincond}. Using the estimates~\eqref{estJG} and the assumption
of our theorem, we obtain
\begin{equation}\label{polsimcond}
4\|J\|\|\mathcal{B}\|_{B(H)}\|\Gamma\|\leqslant
2\pi\varepsilon<\frac{1}{6}<1.
\end{equation}
Thus, all the other assertions of our theorem follow directly from Theorem~\ref{polmainsim}.
Theorem~\ref{polthconc} is proved.
\end{proof}

\section{Main result}\label{polsec4}

In this section, we formulate and prove our main result about uniqueness and local
stability of partial inverse problem for the operator $\mathcal{A}-\mathcal{B}$.
Let $\mathcal{B}_1$, $\mathcal{B}_2\in B(H)$ be perturbations of the operator
$\mathcal{A}$. We denote by $\{\lambda_n(\mathcal{B}_m)\}_{n\geqslant 0}$
the spectrum of the operators $\mathcal{A}-\mathcal{B}_m$ for $m=1, 2$.
We number the eigenvalues $\lambda_n(\mathcal{B}_m)$ of $\mathcal{A}-\mathcal{B}_m$
according to the diagonal representation of the similar operator
$\mathcal{A}-J\mathcal{X}_*^m$, that is,
$\lambda_n(\mathcal{B}_m)=\lambda_n-\big((J\mathcal{X}_*^m)e_n, e_n\big)_H$.
Then $\big((\mathcal{A}-J\mathcal{X}_*^m)e_n, e_n\big)=\lambda_n(\mathcal{B}_m)$.
\begin{theorem}\label{polthmain}
There exists $\varepsilon\in \big(0, 1/(12\pi)\big)$ such that, if
$\lambda_n(\mathcal{B}_1)=\lambda_n(\mathcal{B}_2)$ for all $n\geqslant 0$,
$\|\mathcal{B}_m\|_{B(H)}\leqslant \varepsilon$, $m=1, 2$, and
\begin{equation}\label{polcondB}
\big|\big(J(\mathcal{B}_2-\mathcal{B}_1)e_n, e_n\big)_{H}\big|\geqslant
(1-M)\|\mathcal{B}_2-\mathcal{B}_1\|_{B(H)},
\end{equation}
where
\begin{equation}\label{polM}
M=\frac{6\pi\varepsilon(1-3\pi\varepsilon)}{2-9\pi\varepsilon},
\end{equation}
then $\mathcal{B}_1=\mathcal{B}_2$. Moreover, the following estimates
hold
\begin{equation}\label{polstabcond}
\frac{\big|\lambda_n(\mathcal{B}_1)-\lambda_n(\mathcal{B}_2)\big|}{M+1}
\leqslant \|\mathcal{B}_2-\mathcal{B}_1\|_{B(H)}\leqslant
\frac{\big|\lambda_n(\mathcal{B}_1)-\lambda_n(\mathcal{B}_2)\big|}{1-2M}.
\end{equation}
\end{theorem}
\begin{proof}
By Theorem~\ref{polthconc}, the operator $\mathcal{A}-\mathcal{B}_m$ is similar to
$\mathcal{A}-J\mathcal{X}_*^m$, where $\mathcal{X}_*^m$ is a solution of the
nonlinear equation from Theorem~\ref{polmainsim}:
\begin{equation}\label{noneqi}
\mathcal{X}^m_*=\mathcal{B}_m+\mathcal{B}_m\Gamma\mathcal{X}_*^m-(\Gamma\mathcal{X}_*^m)
J\mathcal{X}_*^m, \qquad m=1, 2.
\end{equation}
Now we represent the operator $\mathcal{A}-J\mathcal{X}_*^m$ in the form
\[
\mathcal{A}-J\mathcal{X}_*^m=\mathcal{A}-J\mathcal{B}_m-J(\mathcal{X}_*^m-\mathcal{B}_m).
\]
Recall that $e_n$, $n\geqslant 0$, are the eigenfunctions of the operator
$\mathcal{A}$, and they form an orthonormal basis in $H$.
We apply $e_n$ to both sides of the last identity. Taking the scalar product
with $e_n$ and using $\big((\mathcal{A}-J\mathcal{X}_*^m)e_n, e_n\big)_{H}
=\lambda_n(\mathcal{B}_m)$ and $(\mathcal{A}e_n, e_n)_{H}=\lambda_n$, we obtain
\[
\lambda_n(\mathcal{B}_m)=\lambda_n-(J\mathcal{B}_me_n, e_n)_{H}
-\big(J(\mathcal{X}_*^m-\mathcal{B}_m)e_n, e_n\big)_{H}, \qquad m=1, 2.
\]
Subtracting the second equality from the first and taking absolute values on both
sides of the resulting equality, we get
\begin{equation}\label{prom1}
\Big|\lambda_n(\mathcal{B}_1)-\lambda_n(\mathcal{B}_2)
-\big(J(\mathcal{B}_2-\mathcal{B}_1)e_n, e_n\big)_{H}\Big|
\leqslant \Big|\big(J(\mathcal{X}_*^2-\mathcal{B}_2)e_n
-J(\mathcal{X}_*^1-\mathcal{B}_1)e_n, e_n\big)_{H}\Big|.
\end{equation}
Now we estimate the right-hand side of \eqref{prom1}. Applying the operator $J$
to \eqref{noneqi} and using Property 5) of Definition~\ref{poldef8}, we obtain
$J(\mathcal{X}_*^m-\mathcal{B}_m)=J(\mathcal{B}_m\Gamma\mathcal{X}_*^m)$, $m=1, 2$.
Therefore, the boundedness of the operators $J$, $\Gamma$, and $\mathcal{B}_m$,
$m=1, 2$, gives
\begin{equation}\label{prom7}
\begin{aligned}
&\Big|\big(J(\mathcal{X}_*^2-\mathcal{B}_2)e_n
-J(\mathcal{X}_*^1-\mathcal{B}_1)e_n, e_n\big)_{H}\Big|=
\Big|\big(J(\mathcal{B}_2\Gamma\mathcal{X}_*^2)e_n
-J(\mathcal{B}_1\Gamma\mathcal{X}_*^1)e_n, e_n\big)_{H}\Big|\\
&\leqslant \|J(\mathcal{B}_2-\mathcal{B}_1)\Gamma\mathcal{X}_*^2\|_{B(H)}
+\|J\big(\mathcal{B}_1\Gamma(\mathcal{X}_*^2-\mathcal{X}_*^1)\big)\|_{B(H)} \\
&\leqslant \|\mathcal{B}_2-\mathcal{B}_1\|_{B(H)}\|\Gamma\mathcal{X}_*^2\|_{B(H)}
+\|\mathcal{B}_1\|_{B(H)}\|\Gamma(\mathcal{X}_*^2-\mathcal{X}_*^1)\|_{B(H)}.
\end{aligned}
\end{equation}
It remains to estimate $\|\Gamma(\mathcal{X}_*^2-\mathcal{X}_*^1)\|_{B(H)}$
and $\|\Gamma\mathcal{X}_*^2\|_{B(H)}$. Using Theorems~\ref{polmainsim}, \ref{polthconc},
and the formulas~\eqref{polnormB}, \eqref{estJG}, we obtain
\begin{equation}\label{gx}
\begin{aligned}
\|\Gamma\mathcal{X}_*^m\|_{B(H)} &\leqslant \|\Gamma\|\|\mathcal{X}_*^m\|_{B(H)}
\leqslant\frac{\pi}{2}\|\mathcal{X}_*^m\|_{B(H)} \\
&\leqslant \frac{\pi}{2}
\Big(\|\mathcal{X}_*^m-\mathcal{B}_m\|_{B(H)}+\|\mathcal{B}_m\|_{B(H)}\Big)
\leqslant 2\pi\|\mathcal{B}_m\|_{B(H)}\leqslant 2\pi\varepsilon<1
\end{aligned}
\end{equation}
for $m=1, 2$. Return to Equation \eqref{noneqi}. We have
\begin{align*}
\|\mathcal{X}_*^2-\mathcal{X}_*^1\|_{B(H)} &\leqslant
\|\mathcal{B}_2-\mathcal{B}_1\|_{B(H)}
+\|\mathcal{B}_2\Gamma\mathcal{X}_*^2-\mathcal{B}_1\Gamma\mathcal{X}_*^1\|_{B(H)}
+\|(\Gamma\mathcal{X}_*^1)J\mathcal{X}_*^1-(\Gamma\mathcal{X}_*^2)J\mathcal{X}_*^2\|_{B(H)}\\
&\leqslant \|\mathcal{B}_2-\mathcal{B}_1\|_{B(H)}
+\|(\mathcal{B}_2-\mathcal{B}_1)\Gamma\mathcal{X}_*^1\|_{B(H)}
+\|\mathcal{B}_1\Gamma(\mathcal{X}_*^2-\mathcal{X}_*^1)\|_{B(H)} \\
&\phantom{123}+\|\Gamma(\mathcal{X}_*^1-\mathcal{X}_*^2)J\mathcal{X}_*^1\|_{B(H)}
+\|(\Gamma\mathcal{X}_*^2)J(\mathcal{X}_*^1-\mathcal{X}_*^2)\|_{B(H)}.
\end{align*}
The boundedness of the operators $J$, $\Gamma$, and $\mathcal{B}_m$,
$m=1, 2$, and the relations \eqref{polnormB}, \eqref{estJG}, \eqref{gx},
imply that
\begin{align*}
\|\mathcal{X}_*^2-\mathcal{X}_*^1\|_{B(H)} &\leqslant
2\|\mathcal{B}_2-\mathcal{B}_1\|_{B(H)}
+\frac{\pi}{2}\Big(\|\mathcal{B}_1\|_{B(H)}\|\mathcal{X}_*^2-\mathcal{X}_*^1\|_{B(H)}\\
&\phantom{123}+\|\mathcal{X}_*^1\|_{B(H)}\|\mathcal{X}_*^2-\mathcal{X}_*^1\|_{B(H)}
+\|\mathcal{X}_*^2\|_{B(H)}\|\mathcal{X}_*^2-\mathcal{X}_*^1\|_{B(H)}\Big)\\
&\leqslant 2\|\mathcal{B}_2-\mathcal{B}_1\|_{B(H)}
+\frac{9\pi\varepsilon}{2}\|\mathcal{X}_*^2-\mathcal{X}_*^1\|_{B(H)}.
\end{align*}
Since $0<\varepsilon<1/(12\pi)$, the last inequality gives
\begin{equation}\label{x2-x1}
\|\mathcal{X}_*^2-\mathcal{X}_*^1\|_{B(H)}
\leqslant\frac{4\|\mathcal{B}_2-\mathcal{B}_1\|_{B(H)}}{2-9\pi\varepsilon}.
\end{equation}

Now we can return to the inequality \eqref{prom1}. Using the relations
\eqref{prom7}~--~\eqref{x2-x1}, we obtain
\begin{equation}\label{polprom2}
\begin{aligned}
\Big|\lambda_n(\mathcal{B}_1)-\lambda_n(\mathcal{B}_2)
-\big(J(\mathcal{B}_2-\mathcal{B}_1)e_n, e_n\big)_{H}\Big|
&\leqslant 2\pi\varepsilon\|\mathcal{B}_2-\mathcal{B}_1\|_{B(H)}
+\frac{\pi\varepsilon}{2}\|\mathcal{X}_*^2-\mathcal{X}_*^1\|_{B(H)}\\
&\leqslant M\|\mathcal{B}_2-\mathcal{B}_1\|_{B(H)},
\end{aligned}
\end{equation}
where $M$ has the form \eqref{polM}. The condition $0<\varepsilon<1/(12\pi)$
implies that $M>0$ and, moreover,
\begin{equation}\label{polprom3}
M=\frac{6\pi\varepsilon(1-3\pi\varepsilon)}{2-9\pi\varepsilon}<6\pi\varepsilon<\frac{1}{2}.
\end{equation}
Applying the triangle inequality to \eqref{polprom2}, we get
\begin{equation}\label{poldang}
\Big|\big|\big(J(\mathcal{B}_2-\mathcal{B}_1)e_n, e_n\big)_{H}\big|
-\big|\lambda_n(\mathcal{B}_1)-\lambda_n(\mathcal{B}_2)\big|\Big|
\leqslant M\|\mathcal{B}_2-\mathcal{B}_1\|_{B(H)}.
\end{equation}
Now we rewrite the outer modulus as a two-sided inequality and obtain
\begin{equation}\label{prom4}
\begin{aligned}
\big|\lambda_n(\mathcal{B}_1)-\lambda_n(\mathcal{B}_2)\big|
&- M\|\mathcal{B}_2-\mathcal{B}_1\|_{B(H)}\leqslant
\big|\big(J(\mathcal{B}_2-\mathcal{B}_1)e_n, e_n\big)_{H}\big| \\
&\leqslant \big|\lambda_n(\mathcal{B}_1)-\lambda_n(\mathcal{B}_2)\big|
+M\|\mathcal{B}_2-\mathcal{B}_1\|_{B(H)}.
\end{aligned}
\end{equation}
The first relation gives
\begin{equation}\label{prom5}
\big|\lambda_n(\mathcal{B}_1)-\lambda_n(\mathcal{B}_2)\big|\leqslant
M\|\mathcal{B}_2-\mathcal{B}_1\|_{B(H)}
+\big|\big(J(\mathcal{B}_2-\mathcal{B}_1)e_n, e_n\big)_{H}\big|
\leqslant (M+1)\|\mathcal{B}_2-\mathcal{B}_1\|_{B(H)}.
\end{equation}
Using the condition \eqref{polcondB} and the second inequality in \eqref{prom4},
we get
$$
(1-M)\|\mathcal{B}_2-\mathcal{B}_1\|_{B(H)}\leqslant
\big|\lambda_n(\mathcal{B}_1)-\lambda_n(\mathcal{B}_2)\big|
+M\|\mathcal{B}_2-\mathcal{B}_1\|_{B(H)}.
$$
Thus,
\begin{equation}\label{prom6}
(1-2M)\|\mathcal{B}_2-\mathcal{B}_1\|_{B(H)}\leqslant
\big|\lambda_n(\mathcal{B}_1)-\lambda_n(\mathcal{B}_2)\big|.
\end{equation}
Using \eqref{polprom3} and the formulas~\eqref{prom5}, \eqref{prom6},
we obtain \eqref{polstabcond}. Since $\lambda_n(\mathcal{B}_1)=\lambda_n(\mathcal{B}_2)$,
the inequalities \eqref{polstabcond} imply that $\mathcal{B}_1=\mathcal{B}_2$.
Theorem~\ref{polthmain} is proved.
\end{proof}
\begin{remark}\label{polremeps}
The precise range of $\varepsilon$ is determined by three conditions. First,
the similarity of the operators requires that inequality~\eqref{polsimcond} hold. Second,
the intermediate estimates require inequality~\eqref{x2-x1}. Third,
$M$ must be strictly less than $1/2$. The value $1/(12\pi)$ is chosen to satisfy
all three conditions with a margin. The optimal value within this method is
discussed in the next remark.
\end{remark}
\begin{remark}
The condition on $\varepsilon$ is not optimal within the framework of the present
method. To establish optimality, one would have to replace the rough inequality
$\|\Gamma\mathcal{X}_*^1\|_{B(H)}<1$ by the sharper bound
$\|\Gamma\mathcal{X}_*^1\|_{B(H)}\leqslant 2\pi\varepsilon$ in deriving
\eqref{x2-x1}. In that case, the required extremal value of $\varepsilon$
is determined by the condition $M<1/2$ and is the smaller root of
$32\pi^2\varepsilon^2-19\pi\varepsilon+2=0$. Numerical computation shows,
however, that the difference between this root and $1/(12\pi)$
is approximately $0.017$. Hence our value is practically optimal
(again, within the framework of the present method).
\end{remark}
\begin{remark}
Condition \eqref{polcondB} means that the diagonal part of the operator
$\mathcal{B}_2-\mathcal{B}_1$ in the basis $\{e_n\}$ is not too small compared to
the norm of the difference. This allows us to avoid an a priori specification
of the perturbation.
\end{remark}
\begin{remark}
In order to obtain the right-hand side of the estimate \eqref{polstabcond}, condition
\eqref{polcondB} must hold. At the same time, the left-hand side of the estimate
is obtained solely from the properties of the operator $\mathcal{A}-\mathcal{B}$.
\end{remark}

\section{Examples}\label{polsec5}

In this section, we give examples of various classes of operators that satisfy
our abstract Theorem~\ref{polthmain}. In each case, we restate this theorem so that
its concrete conditions become visible in the given setting. In the first four examples,
the unperturbed operator $\mathcal{A}$ is the same, so we describe its properties. Let
$H=L^2(0, 1)$ and $\mathcal{A}: D(\mathcal{A})\subset L^2(0, 1)\to L^2(0, 1)$
be defined by $\mathcal{A}y=(-1)^ky^{(2k)}$ with the domain
$D(\mathcal{A})=\{y\in W_2^{2k}(0, 1): y^{(2j-2)}(0)=y^{(2j-2)}(1)=0,
1\leqslant j\leqslant k\}$. This operator is a
self-adjoint operator with compact resolvent and satisfies the other properties
given in the Introduction. The eigenvalues are $\lambda_n=(\pi n)^{2k}$, $n\geqslant 1$,
the corresponding eigenfunctions are $e_n(x)=\sqrt{2}\sin \pi nx$, $x\in (0, 1)$,
$n\geqslant 1$, and they form an orthonormal basis in $L^2(0, 1)$. Moreover, for these
eigenvalues we obviously have $\gamma>1$. Note that Dirichlet-type boundary
conditions are chosen only for definiteness, in order to rewrite all the conditions of
the theorem in clear terms. Here the indexing starts from $n=1$. For other boundary
conditions it may start from $n=0$, which does not affect the result. In general, the
boundary conditions may be arbitrary, provided they guarantee that $\mathcal{A}$ has
all the properties described in the Introduction.

\subsection{The operator of multiplication by a potential}\label{sec5.1}

As the operator $\mathcal{B}$, we take the classical operator of multiplication
by a potential: $(\mathcal{B}y)(x)=-q(x)y(x)$, where $q\in L^\infty(0, 1)$ is a
complex-valued function. Moreover, we suppose that
$\|q\|_{L^\infty(0, 1)}\leqslant \varepsilon$. Thus, the operator
$\mathcal{A}-\mathcal{B}$ has the form
$$
((\mathcal{A}-\mathcal{B})y)(x)=(-1)^ky^{(2k)}(x)+q(x)y(x), \qquad x\in (0, 1),
$$
with the domain $D(\mathcal{A}-\mathcal{B})=D(\mathcal{A})$. In this case
the operator $\mathcal{A}-\mathcal{B}$ is not self-adjoint, but it still has
a compact resolvent, and its spectrum consists of complex eigenvalues
$\lambda_n(q)$, $n\geqslant 1$, which we index in order of increasing modulus.

The operator $\mathcal{B}$ is bounded and by definition
$$
\|\mathcal{B}\|_{B(L^2(0, 1))}=\sup_{y\ne 0}
\frac{\|\mathcal{B}y\|_{L^2(0, 1)}}{\|y\|_{L^2(0, 1)}}\leqslant \|q\|_{L^\infty(0, 1)}
\leqslant\varepsilon.
$$
Thus, the condition \eqref{polnormB} holds. It remains to express
$\big(J(\mathcal{B}_2-\mathcal{B}_1)e_n, e_n\big)_{L^2(0, 1)}$. Since $J$
is the projection onto the diagonal in the basis $\{e_n\}_{n\geqslant 1}$
in $B(L^2(0, 1))$, we have
$$
\big(J(\mathcal{B}_2-\mathcal{B}_1)e_n, e_n\big)_{L^2(0, 1)}
=-2\int_0^1(q_2(x)-q_1(x))\sin^2\pi nx\,dx.
$$

Therefore, we can reformulate Theorem~\ref{polthmain} for this case.
\begin{theorem}\label{thmult}
There exists $\varepsilon\in \big(0, 1/(12\pi)\big)$ such that, if
$\lambda_n(q_1)=\lambda_n(q_2)$ for all $n\geqslant 1$,
$\|q_m\|_{L^\infty(0, 1)}\leqslant \varepsilon$, $m=1, 2$, and
\begin{equation}\label{condsimmult}
2\Big|\int_0^1(q_2(x)-q_1(x))\sin^2\pi nx\,dx\Big|\geqslant
(1-M)\|q_2-q_1\|_{L^\infty(0, 1)}
\end{equation}
for some $n\geqslant 1$, where $M$ has the form \eqref{polM},
then $q_1=q_2$ a.e. on $(0, 1)$. Moreover, the following estimates hold
$$
\frac{\big|\lambda_n(q_1)-\lambda_n(q_2)\big|}{M+1}
\leqslant \|q_2-q_1\|_{L^\infty(0, 1)}\leqslant
\frac{\big|\lambda_n(q_1)-\lambda_n(q_2)\big|}{1-2M}.
$$
\end{theorem}
\begin{remark}\label{polremcond}
Condition \eqref{condsimmult} is a genuine restriction and is not satisfied
automatically. For instance, let $q_1=0$ and $q_2(x)=\varepsilon\sin 2\pi x$
with $0<\varepsilon<1/(12\pi)$. Then $\|q_2\|_{L^\infty(0, 1)}\leqslant\varepsilon$
and, for every $n\geqslant 1$,
\[
\int_0^1 \sin 2\pi x\,\sin^2\pi nx\,dx=0,
\]
so the left-hand side of \eqref{condsimmult} vanishes, while the right-hand side
is positive. Hence the condition fails. At the same time, the condition is
satisfiable: for $q_1=0$ and $q_2\equiv\varepsilon$, the left-hand
side equals $\varepsilon$, while the right-hand side is $(1-M)\varepsilon$, and
the inequality holds since $M>0$. Thus \eqref{condsimmult} is neither trivial
nor automatic.
\end{remark}

As noted in the Introduction, we know of only three papers devoted to partial inverse
problems for operators of this type. Yurko \cite{Yurko2000} recovered the
coefficient $q$ from the Weyl matrix, which is a completely different approach
compared to ours. Chen et al.~\cite{Chen} recovered a summable potential $q$ on the
half-interval $(1/2,1)$ from the eigenvalues $\{\lambda_n(q)\}$ of a fourth-order
operator (the case $k=2$) with the boundary conditions $y(0)=y'(0)=y(1)=y'(1)=0$.
It was assumed that the potential is known a priori on the interval $(0, 1/2)$.
However, as Bondarenko noted in her survey \cite[Sec.~5]{Bondarenko23},
this result is erroneous.

The result closest to Theorem~\ref{thmult} is the article by Khachatryan
\cite{Khachatryan}, in which a symmetric potential (i.\,e. essentially specified on
half of the interval) with a sufficiently small $L^2$-norm is recovered from one
spectrum of the operator $\mathcal{A}-\mathcal{B}$. Moreover, Khachatryan
assumed that the eigenvalues $\{\lambda_n(q)\}$ are close to the
eigenvalues of the operator $\mathcal{A}$. In Theorem~\ref{thmult}, we drop
the requirement that the potential be known a priori somewhere and we also drop the
symmetry assumption on $q$. The only conditions we impose are its smallness in the
$L^\infty$-norm and condition~\eqref{condsimmult}.

The second part of Theorem~\ref{thmult} concerns the local stability of the problem
for the operator $\mathcal{A}-\mathcal{B}$. For the Hochstadt--Lieberman problem
(the case $k=1$), this result was obtained by Buterin and Bondarenko in
\cite{ButBond}. Using the idea from that paper, Bondarenko \cite{Bond42}, \cite{Bond43}
developed a unified approach to solving partial inverse problems. In particular,
it yields both local and global stability (see \cite{Bondarenko23} for more details).
However, for operators of higher order, results on local stability are not known
to us. Thus, this result is new for a very broad class of differential operators.

\subsection{The operator with constant translations}\label{sec5.2}

In this subsection we consider the even-order operator with two constant translations.
In order to define this operator we need two additional objects. By $\mathcal{L}$ we
denote the operator of continuation by zero outside $(0, 1)$, while $\mathcal{R}$
stands for the operator of restriction to $(0, 1)$. The operator $\mathcal{L}$ acts
from $L^2(0, 1)$ into $L^2(\mathbb{R})$ and continues the function by zero
outside $(0, 1)$, while the operator $\mathcal{R}$ acts from $L^2(\mathbb{R})$
into $L^2(0, 1)$ and makes the restriction:
$$
\mathcal{L}y=
\begin{cases}
y \; &\text{in}\quad (0, 1)\\
0 \; &\text{outside} \quad (0, 1)
\end{cases},
\qquad \mathcal{R}y=y \quad \text{on} \quad (0, 1).
$$
We define the translation operator $\mathcal{T}$ in $L^2(\mathbb{R})$:
$$
(\mathcal{T}(\widetilde{\alpha})y)(x)=y(x+\widetilde{\alpha}), \qquad x\in\mathbb{R},
$$
where $\widetilde{\alpha}\in [-1, 1]$ is a parameter.

Let $p$, $q\in L^\infty(0, 1)$ be complex-valued functions and satisfy the estimate
\begin{equation}\label{polconddelay}
\|p\|_{L^\infty(0, 1)}\leqslant \frac{\varepsilon}{2}, \qquad
\|q\|_{L^\infty(0, 1)}\leqslant\frac{\varepsilon}{2}.
\end{equation}
As the operator $\mathcal{B}$, we take the operator with two constant translations
$\mathcal{B}=-p\mathcal{R}\mathcal{T}(\alpha)\mathcal{L}
-q\mathcal{R}\mathcal{T}(-\beta)\mathcal{L}$, where $\alpha$, $\beta\in [0, 1]$.
Thus, the operator $\mathcal{A}-\mathcal{B}$ has the form
$$
((\mathcal{A}-\mathcal{B})y)(x)=(-1)^ky^{(2k)}(x)+p(x)y(x+\alpha)+q(x)y(x-\beta),
\quad x\in (0, 1), \quad \alpha, \beta\in [0, 1],
$$
with the domain $D(\mathcal{A}-\mathcal{B})=D(\mathcal{A})$. Here the function
$y\in D(\mathcal{A}-\mathcal{B})$ is supposed to be continued by zero outside the
segment $[0, 1]$, and after that, the translation is restricted to the segment $[0, 1]$.

We first discuss the degenerate cases. If $\alpha=\beta=0$, then the
operator $\mathcal{A}-\mathcal{B}$ is the even-order operator with potential
$p+q$. This case was considered in Section~\ref{sec5.1}, and only the sum $p+q$
can be recovered, not $p$ and $q$ separately. If $\alpha=1$ or $\beta=1$, then
one of the terms in $\mathcal{B}$ vanishes, and only one of the functions $p$, $q$
can be recovered. If $\alpha=\beta=1$, then $\mathcal{B}=0$, and the spectrum
coincides with $\sigma(\mathcal{A})$ for all $p$, $q$. In all these
cases the assertion of Theorem~\ref{thtranslat} below fails.
Thus, in what follows we assume $\alpha$, $\beta\in (0, 1)$.

Let us estimate $\|\mathcal{B}\|_{B(L^2(0, 1))}$. Using \eqref{polconddelay}, we have
\begin{equation}\label{polestBtransl}
\begin{aligned}
\|\mathcal{B}y\|_{L^2(0, 1)}^2
&=\int_0^1\big|p(x)\big(\mathcal{R}\mathcal{T}(\alpha)\mathcal{L}y\big)(x)
+q(x)\big(\mathcal{R}\mathcal{T}(-\beta)\mathcal{L}y\big)(x)\big|^2\,dx \\
&\leqslant 2\int_0^{1-\alpha}|p(x)y(x+\alpha)|^2\,dx
+2\int_\beta^{1}|q(x)y(x-\beta)|^2\,dx \\
&\leqslant 2\|p\|_{L^\infty(0, 1)}^2\|y\|^2_{L^2(0, 1)}
+2\|q\|_{L^\infty(0, 1)}^2\|y\|^2_{L^2(0, 1)}
\leqslant\varepsilon^2\|y\|^2_{L^2(0, 1)}.
\end{aligned}
\end{equation}
Then by definition we have $\|\mathcal{B}\|_{B(L^2(0, 1))}\leqslant\varepsilon$.
Thus, the condition \eqref{polnormB} holds. It remains to express
$\big(J(\mathcal{B}_2-\mathcal{B}_1)e_n, e_n\big)_{L^2(0, 1)}$. Since $J$
is the projection onto the diagonal in the basis $\{e_n\}_{n\geqslant 1}$
in $B(L^2(0, 1))$, we have
\begin{align*}
\big(J(\mathcal{B}_2-\mathcal{B}_1)e_n, e_n\big)_{L^2(0, 1)}
&=-2\int_0^{1-\alpha}(p_2(x)-p_1(x))\sin\pi n(x+\alpha)\sin\pi nx\,dx \\
&\phantom{123}-2\int_\beta^{1}(q_2(x)-q_1(x))\sin\pi n(x-\beta)\sin\pi nx\,dx.
\end{align*}

We denote the eigenvalues of the operator $\mathcal{A}-\mathcal{B}$
by $\lambda_n(p, q)$, $n\geqslant 1$, numbered in order of increasing modulus.
Thus, we can reformulate Theorem~\ref{polthmain} in the case of two translations.
\begin{theorem}\label{thtranslat}
There exists $\varepsilon\in \big(0, 1/(12\pi)\big)$ such that, if
$\lambda_n(p_1, q_1)=\lambda_n(p_2, q_2)$ for all $n\geqslant 1$,
$\|p_m\|_{L^\infty(0, 1)}\leqslant \varepsilon/2$,
$\|q_m\|_{L^\infty(0, 1)}\leqslant \varepsilon/2$ for $m=1, 2$, $\alpha$, $\beta\in (0, 1)$,
and
\begin{equation}\label{condsimtranslat}
\begin{aligned}
&2\bigg|\int_0^{1-\alpha}(p_2(x)-p_1(x))\sin\pi n(x+\alpha)\sin\pi nx\,dx
+\int_\beta^{1}(q_2(x)-q_1(x))\sin\pi n(x-\beta)\sin\pi nx\,dx\bigg| \\
&\geqslant (1-M)\sqrt{2}\big(\|p_2-p_1\|_{L^\infty(0, 1)}+\|q_2-q_1\|_{L^\infty(0, 1)}\big)
\end{aligned}
\end{equation}
for some $n\geqslant 1$, where $M$ is given by \eqref{polM} and is independent of $\alpha$
and $\beta$, then $p_1=p_2$ and $q_1=q_2$ a.e. on $(0, 1)$.
Moreover, the following estimates hold
$$
\frac{\big|\lambda_n(p_1, q_1)-\lambda_n(p_2, q_2)\big|}{(M+1)\sqrt{2}}
\leqslant \|p_2-p_1\|_{L^\infty(0, 1)}+\|q_2-q_1\|_{L^\infty(0, 1)}\leqslant
\frac{\big|\lambda_n(p_1, q_1)-\lambda_n(p_2, q_2)\big|}{(1-2M)\sqrt{2}}.
$$
\end{theorem}
This theorem is not a direct corollary of Theorem~\ref{polthmain}. Its proof,
however, follows the same lines as that of Theorem~\ref{polthmain}. In addition,
in estimate \eqref{poldang} one has to pass from the abstract operators
$\mathcal{B}_m$, $m=1, 2$, to the concrete ones by applying \eqref{polestBtransl}
to the difference $\mathcal{B}_2-\mathcal{B}_1$.
After that, the same argument from the proof of
Theorem~\ref{polthmain} is repeated, now with the concrete operators and
with inequality \eqref{condsimtranslat} used in place of \eqref{polcondB}.
This yields the statement of the theorem.

As in Remark~\ref{polremcond}, condition \eqref{condsimtranslat} is a genuine restriction:
it is not satisfied automatically, and it is satisfiable (e.g., for constant
$p_2-p_1$, $q_2-q_1$, and suitable $\alpha$ and $\beta$).

Previously, the partial inverse problems for the operator $\mathcal{A}-\mathcal{B}$
were considered only for the case $k=1$ with $p=0$ and $q=0$ on $(0, \beta)$.
Bondarenko and Yurko \cite{BondYurk} established the uniqueness theorem for two subspectra
and provided a constructive algorithm for finding the solution when $q\in L^2(0, 1)$ is
known a priori for $x\in [3\beta/2, 1-\frac{\beta}{2}]$, $\beta\in [1/3, 1/2)$.
Djuri\'c and Vladi\v{c}i\'c~\cite{DjuricVlad} proved
that two spectra uniquely determine the potential $q$ on the set
$(\beta, 3\beta/2)\cup (1-\beta, 2\beta)\cup (1-\beta/2, 1)$.
It is also assumed here that $q=0$ on $(0, \beta)$. Moreover, they established
that if $q$ is known on the set $(3\beta/2, 1/2+\beta/4)$ as well as the
integral $\int_{1/2+\beta/4}^{1-\beta}q(x)\,dx$, then two spectra uniquely determine
$q$ on $(\beta, 1)$. These results were later generalized by
Buterin et al.~\cite{ButerinMal}. To the best of our knowledge, no local stability
theorems are currently available for partial inverse problems for operators with
translations.

In Theorem~\ref{thtranslat}, we present an alternative formulation for partial
inverse problems, where the unique recovery of both coefficients requires
condition~\eqref{condsimtranslat} and a single spectrum. Moreover, this result
remains valid in the case of an even-order operator $k>1$. It is worth noting
separately that even for complete inverse problems, previous results were known
exclusively for operators with delay, whereas formulations involving two
opposite-direction translations have not been studied before.

We also obtain a completely new result establishing two-sided local stability
estimates. Note that the result of Theorem~\ref{thtranslat} carries over to the
case where the perturbation $\mathcal{B}$ contains an arbitrary finite number
of terms with both delay and advance. In this context, it is worth referring
once again to~\cite{ButerinMal}.

We consider the operator $\mathcal{A}-\mathcal{B}$ from \cite{ButerinMal} with two
delays of the form
\begin{equation}\label{pola-bdel}
((\mathcal{A}-\mathcal{B})y)(x)=-y''(x)+p(x)y(x-\alpha)+q(x)y(x-\beta),
\quad x\in (0, 1), \quad \alpha, \beta\in [0, 1],
\end{equation}
with the domain $D(\mathcal{A}-\mathcal{B})=D(\mathcal{A})$. Here the function
$y\in D(\mathcal{A}-\mathcal{B})$ is supposed to be continued by zero outside the
segment $[0, 1]$, and after that, the translation is restricted to the segment $[0, 1]$.

In this case we can restate~Theorem~\ref{thtranslat}.
\begin{corollary}\label{corthtranslat}
For the operator $\mathcal{A}-\mathcal{B}$ of the form \eqref{pola-bdel} the statement
of Theorem~\ref{thtranslat} remains valid with condition
\begin{equation}\label{condsimtranslat2}
\begin{aligned}
&2\bigg|\int_\alpha^{1}(p_2(x)-p_1(x))\sin\pi n(x-\alpha)\sin\pi nx\,dx
+\int_\beta^{1}(q_2(x)-q_1(x))\sin\pi n(x-\beta)\sin\pi nx\,dx\bigg| \\
&\geqslant (1-M)\sqrt{2}\big(\|p_2-p_1\|_{L^\infty(0, 1)}+\|q_2-q_1\|_{L^\infty(0, 1)}\big)
\end{aligned}
\end{equation}
in place of \eqref{condsimtranslat}, for $\alpha$, $\beta\in (0, 1)$.
\end{corollary}

In~\cite[Example~B]{ButerinMal}, it was established for the complete inverse problem
that the simultaneous recovery of both functions $p$ and $q$ is impossible in general for
a Sturm--Liouville operator with two delays, and a corresponding counterexample
was constructed for $1/2\leqslant\alpha<\beta<1$. Corollary~\ref{corthtranslat} does not
contradict this paper. On the contrary, it is completely consistent with it,
since the non-degeneracy condition~\eqref{condsimtranslat2} fails for that
counterexample. Indeed, rescaling the counterexample from~\cite[Example~B]{ButerinMal}
from $(0, \pi)$ to $(0, 1)$ via $x \mapsto\pi x$ with $\alpha = a_1/\pi$, $\beta = a_2/\pi$
and multiplying the non-trivial potentials $p_2$, $q_2$ by a sufficiently small
parameter $\delta>0$, we satisfy the smallness assumption $\|p_2\|_{L^\infty(0, 1)}$,
$\|q_2\|_{L^\infty(0, 1)}\leqslant \varepsilon/2$. Comparing $p_2$, $q_2$ with
the trivial pair $p_1=q_1=0$, it follows directly from the explicit
piecewise-constant definitions in~\cite{ButerinMal} that
the function $p_2(x)$ is odd with respect to the midpoint $x =(\alpha+1)/2$ of
the interval $[\alpha, 1]$, while $q_2(x)$ is odd with respect to $x=(\beta+1)/2$.
In particular, both $p_2$ and $q_2$ have zero mean on $(0, 1)$,
whereas $\cos\pi n(2x-\alpha)$ and $\cos\pi n(2x-\beta)$ are even with respect
to $(\alpha+1)/2$ and $(\beta+1)/2$, respectively. Consequently, both integrals
on the left-hand side of~\eqref{condsimtranslat2} vanish identically for all
$n \geqslant 1$, while the right-hand side is strictly positive. Thus, this
counterexample violates the assumptions of Corollary~\ref{corthtranslat},
confirming their sharpness.

\subsection{The operator with a homogeneous delay}

As the operator $\mathcal{B}$, we take the homogeneous delay operator
$(\mathcal{B}y)(x)=-q(x)y(\alpha x)$, where $q\in L^\infty(0, 1)$ is a complex-valued
function and $\alpha\in (0, 1)$. We considered the case $\alpha=1$ in
Section~\ref{sec5.1}. We suppose that
\begin{equation}\label{polcondqalpha}
\|q\|_{L^\infty(0, 1)}\leqslant \varepsilon\sqrt{\alpha},
\end{equation}
where $\varepsilon$ is independent of $\alpha$. Therefore, the operator
$\mathcal{A}-\mathcal{B}$ has the form
$$
((\mathcal{A}-\mathcal{B})y)(x)=(-1)^ky^{(2k)}(x)+q(x)y(\alpha x), \qquad x\in (0, 1),
\qquad \alpha\in (0, 1),
$$
with the domain $D(\mathcal{A}-\mathcal{B})=D(\mathcal{A})$.

Following the same scheme as in Section~\ref{sec5.1}, we first verify that
$\mathcal{B}$ is bounded. Using \eqref{polcondqalpha}, for any $y\in L^2(0, 1)$ we get
\begin{align*}
\|\mathcal{B}y\|_{L^2(0, 1)}^2 &= \int_0^1|q(x)y(\alpha x)|^2\,dx
=\frac{1}{\alpha}\int_0^\alpha\left|q\left(\frac{t}{\alpha}\right)y(t)\right|^2\,dt \\
&\leqslant \frac{\|q\|_{L^\infty(0, 1)}^2}{\alpha}\int_0^1|y(t)|^2\,dt
=\varepsilon^2\|y\|_{L^2(0, 1)}^2.
\end{align*}
Then by definition we have $\|\mathcal{B}\|_{B(L^2(0, 1))}\leqslant\varepsilon$.
Note that this bound is sharp: $\|\mathcal{B}\|_{B(L^2(0, 1))}=\|q\|_{L^\infty(0,
1)}/\sqrt{\alpha}$. Thus, the condition \eqref{polnormB} holds.
Arguing as in Section~\ref{sec5.1}, we arrive at condition~\eqref{condsimmultalpha} below.

Again we denote the eigenvalues of the operator $\mathcal{A}-\mathcal{B}$
by $\lambda_n(q)$, $n\geqslant 1$, numbered in order of increasing modulus.
Thus, we can reformulate Theorem~\ref{polthmain} in the case of homogeneous delay.
\begin{theorem}
There exists $\varepsilon\in \big(0, 1/(12\pi)\big)$ such that, if
$\lambda_n(q_1)=\lambda_n(q_2)$ for all $n\geqslant 1$,
$\|q_m\|_{L^\infty(0, 1)}\leqslant \varepsilon\sqrt{\alpha}$ for $m=1, 2$, and
\begin{equation}\label{condsimmultalpha}
\Big|\int_0^1(q_2(x)-q_1(x))\sin\pi n\alpha x\,\sin\pi nx\,dx\Big|\geqslant
\frac{1-M}{2\sqrt{\alpha}}\|q_2-q_1\|_{L^\infty(0, 1)}
\end{equation}
for some $n\geqslant 1$, where $M$ is given by \eqref{polM} and is independent of $\alpha$,
then $q_1=q_2$ a.e. on $(0, 1)$. Moreover, the following estimates hold
$$
\frac{\sqrt{\alpha}\big|\lambda_n(q_1)-\lambda_n(q_2)\big|}{M+1}
\leqslant \|q_2-q_1\|_{L^\infty(0, 1)}\leqslant
\frac{\sqrt{\alpha}\big|\lambda_n(q_1)-\lambda_n(q_2)\big|}{1-2M}.
$$
\end{theorem}
As in Remark~\ref{polremcond}, condition \eqref{condsimmultalpha} is a genuine restriction:
it is not satisfied automatically, and it is satisfiable (e.g., for constant
$q_2-q_1$ and suitable $\alpha$).

Previously, the operator $\mathcal{A}-\mathcal{B}$ with a homogeneous delay
was considered only in the special case $k=1$ for a second-order operator.
Djuri\'c \cite{Djuric} established the uniqueness of recovery of a complex-valued
potential $q\in L^2(\alpha, 1)$ from one spectrum of the Dirichlet problem under
the condition $q(x)=0$ for $x\in(0, \alpha)$. Essentially, this is also a kind of
partial inverse problem, where the potential is specified on a certain part of the
interval $(0, 1)$. In addition, he established uniform stability for such a
nonlocal operator. This approach of Djuri\'c served as the basis for
our research. In contrast to \cite{Djuric}, we do not require $q$
to be zero on $(0, \alpha)$. Instead, we require its smallness in the $L^\infty$-norm,
together with condition \eqref{condsimmultalpha}. Under these assumptions,
we show that the potential can be recovered on the entire interval $(0, 1)$.
Moreover, this holds for higher-order operators, and local stability also takes place.

\subsection{Integro-differential operator}
As the operator $\mathcal{B}$, we take the integro-differential operator
$$
(\mathcal{B}y)(x)=-q(x)y(x)-\int_0^xK(x-t)y(t)\,dt,
$$
where $q$, $K\in L^\infty(0, 1)$ are complex-valued functions. We suppose that
\begin{equation}\label{polcondqM}
\|q\|_{L^\infty(0, 1)}\leqslant \frac{\varepsilon}{2}, \qquad
\|K\|_{L^\infty(0, 1)}\leqslant \frac{\varepsilon}{2}.
\end{equation}
Thus, the operator $\mathcal{A}-\mathcal{B}$ has the form
$$
((\mathcal{A}-\mathcal{B})y)(x)=(-1)^ky^{(2k)}(x)+q(x)y(x)
+\int_0^xK(x-t)y(t)\,dt, \qquad x\in(0, 1),
$$
with the domain $D(\mathcal{A}-\mathcal{B})=D(\mathcal{A})$.

Let us estimate $\|\mathcal{B}\|_{B(L^2(0, 1))}$. Using \eqref{polcondqM}
and the Cauchy--Schwarz inequality, for any $y\in L^2(0, 1)$ we obtain
\begin{equation}\label{polestBMq}
\begin{aligned}
\|\mathcal{B}y\|_{L^2(0, 1)}^2 &= \int_0^1\bigg|q(x)y(x)+\int_0^xK(x-t)y(t)\,dt\bigg|^2\,dx\\
&\leqslant 2\int_0^1|q(x)y(x)|^2\,dx+2\int_0^1\bigg|\int_0^x K(x-t)y(t)\,dt\bigg|^2\,dx \\
&\leqslant 2\|q\|_{L^\infty(0, 1)}^2\|y\|_{L^2(0, 1)}^2+2\|y\|_{L^2(0, 1)}^2
\int_0^1\int_0^x|K(x-t)|^2\,dt\,dx \\
&\leqslant 2\big(\|q\|_{L^\infty(0, 1)}^2+\|K\|_{L^\infty(0, 1)}^2\big)\|y\|_{L^2(0, 1)}^2
\leqslant \varepsilon^2\|y\|_{L^2(0, 1)}^2.
\end{aligned}
\end{equation}
Hence, by the definition of the operator norm
$\|\mathcal{B}\|_{B(L^2(0, 1))}\leqslant\varepsilon$.
Therefore, the condition \eqref{polnormB} holds.

It remains to express $\big(J(\mathcal{B}_2-\mathcal{B}_1)e_n, e_n\big)_{L^2(0, 1)}$.
Since $J$ is the projection onto the diagonal in the basis $\{e_n\}_{n\geqslant 1}$
in $B(L^2(0, 1))$, we have
\begin{align*}
\big(J(\mathcal{B}_2-\mathcal{B}_1)e_n, e_n\big)_{L^2(0, 1)}
&=-2\int_0^1(q_2(x)-q_1(x))\sin^2\pi nx\,dx \\
&\phantom{123}-2\int_0^1\int_0^x\big(K_2(x-t)-K_1(x-t)\big)\sin\pi nt\sin\pi n x\,dt\,dx.
\end{align*}

We denote the eigenvalues of the operator $\mathcal{A}-\mathcal{B}$
by $\lambda_n(q, K)$, $n\geqslant 1$, numbered in order of increasing modulus.
Therefore, we can reformulate Theorem~\ref{polthmain} in the case of an integro-differential
operator.
\begin{theorem}\label{thintdif}
There exists $\varepsilon\in \big(0, 1/(12\pi)\big)$ such that, if
$\lambda_n(q_1, K_1)=\lambda_n(q_2, K_2)$ for all $n\geqslant 1$,
$\|q_m\|_{L^\infty(0, 1)}\leqslant \varepsilon/2$,
$\|K_m\|_{L^\infty(0, 1)}\leqslant \varepsilon/2$, for $m=1, 2$, and
\begin{equation}\label{condsimmultMq}
\begin{aligned}
2\bigg|\int_0^1(q_2(x)-q_1(x))\sin^2\pi nx\,dx
&+\int_0^1\int_0^x\big(K_2(x-t)-K_1(x-t)\big)\sin\pi nt\sin\pi n x\,dt\,dx\bigg| \\
&\geqslant (1-M)\sqrt{2}\big(\|q_2-q_1\|_{L^\infty(0, 1)}+\|K_2-K_1\|_{L^\infty(0, 1)}\big)
\end{aligned}
\end{equation}
for some $n\geqslant 1$, where $M$ is given by \eqref{polM},
then $q_1=q_2$ and $K_1=K_2$ a.\,e. on $(0, 1)$. Moreover, the following estimates hold
$$
\frac{\big|\lambda_n(q_1, K_1)-\lambda_n(q_2, K_2)\big|}{(M+1)\sqrt{2}}
\leqslant \|q_2-q_1\|_{L^\infty(0, 1)}+\|K_2-K_1\|_{L^\infty(0, 1)}\leqslant
\frac{\big|\lambda_n(q_1, K_1)-\lambda_n(q_2, K_2)\big|}{(1-2M)\sqrt{2}}.
$$
\end{theorem}

As in Section~\ref{sec5.2}, this theorem is not a direct corollary of
Theorem~\ref{polthmain}, but its proof follows the same lines, with
\eqref{polestBMq} applied to the difference $\mathcal{B}_2-\mathcal{B}_1$
and \eqref{condsimmultMq} used in place of \eqref{polcondB}.

Various aspects of inverse spectral problems for integro-differential operators
in the case $k=1$ have been studied quite actively, and there are many results in
this direction. The strongest results on uniqueness and stability are due to
Buterin \cite{ButerinJDE}
(a survey of recent results on this topic can also be found there). In that paper,
complete uniform stability was established for this case, where $q\in L^2(0, 1)$
is known a priori. As for the partial inverse problem itself, Buterin and Sat
\cite{ButerinSat}, for $q\in L^2(0, 1)$ a priori known on the whole interval and $K$ known
on $(0, 1/2)$, proved existence, uniqueness, and a constructive algorithm for
recovering $K$ on $(1/2, 1)$ from one subspectrum.

It is also worth noting that this line of research was developed further,
but in a different direction. Sat and Yilmaz \cite{SatYilmaz} studied the recovery
of $q$ on $(0, 1/2)$ from one spectrum under the condition that the function
$K$ is known on $(0, 1)$ and the potential $q$ is known on the half-interval $(1/2, 1)$.
However, as Bondarenko noted in her survey \cite[Section~5]{Bondarenko23}, their results
are incorrect, and this problem of recovering $q$ remained open. In this sense,
our Theorem~\ref{thintdif} addresses a related setting of this problem, since we do not
require a priori knowledge of either of the functions $q$ or $K$. Moreover, we
extend this result to the case $k\geqslant 1$.

\subsection{1D Dirac operator}

In this subsection we consider the 1D Dirac operator. Let
$H=L^2\big((0, 1), \mathbb{C}^2\big)=L^2(0, 1)\times L^2(0, 1)$.
The inner product in $H$ is given by
$$
(x, y)=(x_1, y_1)+(x_2, y_2), \qquad (x_i, y_i)=\int_0^1x_i(t)\overline{y_i(t)}\,dt,
\qquad i=1, 2,
$$
for $x=(x_1, x_2)\in H$, $y=(y_1, y_2)\in H$. As the unperturbed operator we
consider the operator $\mathcal{A}: D(\mathcal{A})\subset H\to H$ of the form
$$
\mathcal{A}y=
\begin{pmatrix}
i & 0 \\
0 & -i
\end{pmatrix}
y'
$$
with the domain $D(\mathcal{A})=\{y=(y_1, y_2)\in W_2^1\big((0, 1), \mathbb{C}^2\big):
y_1(0)=y_2(0), y_1(1)=y_2(1)\}$. This operator is self-adjoint with
compact resolvent and satisfies the other properties given in the Introduction.
The eigenvalues $\lambda_n=\pi n$, $n\in\mathbb{Z}$, are simple, and
the corresponding eigenfunctions form an orthonormal basis in $H$. They have the form
$e_n(x)=1/\sqrt{2}\big(e_n^1(x)+e_n^2(x)\big)$, $x\in (0, 1)$, where
$$
e_n^1(x)=
\begin{pmatrix}
e^{-i\pi nx} \\
0
\end{pmatrix},\qquad
e_n^2(x)=
\begin{pmatrix}
0\\
e^{i\pi nx}
\end{pmatrix}, \qquad n\in\mathbb{Z}.
$$
Moreover, for the eigenvalues $\lambda_n=\pi n$, $n\in\mathbb{Z}$,
we obviously have $\gamma>1$.
Note that again the above boundary conditions are chosen only for definiteness.
In general, the boundary conditions may be arbitrary, provided they
guarantee that $\mathcal{A}$ has all the properties described in the Introduction.
Here the eigenvalues are indexed by $n\in\mathbb{Z}$ rather than $n\geqslant 0$.
This does not affect the result.

As the operator $\mathcal{B}$, we take the following operator
$$
(\mathcal{B}y)(x)=
\begin{pmatrix}
0 & -p(x) \\
-q(x) & 0
\end{pmatrix}y(x),
$$
where $p$, $q\in L^\infty(0, 1)$ are complex-valued functions. We suppose that
\begin{equation}\label{polcondpq}
\|p\|_{L^\infty(0, 1)}\leqslant \frac{\varepsilon}{\sqrt{2}}, \qquad
\|q\|_{L^\infty(0, 1)}\leqslant \frac{\varepsilon}{\sqrt{2}}.
\end{equation}
Thus, the operator $\mathcal{A}-\mathcal{B}$ has the form
$$
((\mathcal{A}-\mathcal{B})y)(x)=
\begin{pmatrix}
i & 0 \\
0 & -i
\end{pmatrix}
y'+
\begin{pmatrix}
0 & p(x) \\
q(x) & 0
\end{pmatrix}y(x), \qquad x\in(0, 1),
$$
with the domain $D(\mathcal{A}-\mathcal{B})=D(\mathcal{A})$.

Let us estimate $\|\mathcal{B}\|_{B(H)}$. Using \eqref{polcondpq}, for any $y\in H$
we get
\begin{equation}\label{polestBDirac}
\begin{aligned}
\|\mathcal{B}y\|_{H}^2 &= \int_0^1|p(x)y_2(x)|^2\,dx+\int_0^1|q(x)y_1(x)|^2\,dx\\
&\leqslant \|p\|_{L^\infty(0, 1)}^2\|y_2\|^2_{L^2(0, 1)}+\|q\|_{L^\infty(0, 1)}^2
\|y_1\|_{L^2(0, 1)}^2
\leqslant \varepsilon^2\|y\|_{H}^2.
\end{aligned}
\end{equation}
Hence, by the definition of the operator norm $\|\mathcal{B}\|_{B(H)}\leqslant\varepsilon$.
Therefore, the condition \eqref{polnormB} holds.

It remains to express
$\big(J(\mathcal{B}_2-\mathcal{B}_1)e_n, e_n\big)_{H}$. Since $J$
is the projection onto the diagonal in the basis $\{e_n\}_{n\in\mathbb{Z}}$
in $B(H)$, we have
$$
\big(J(\mathcal{B}_2-\mathcal{B}_1)e_n, e_n\big)_{H}
=-\frac{1}{2}\int_0^1\Big(\big(p_2(x)-p_1(x)\big)e^{i2\pi nx}
+\big(q_2(x)-q_1(x)\big)e^{-i2\pi nx}\Big)\,dx.
$$

We denote the eigenvalues of the operator $\mathcal{A}-\mathcal{B}$
by $\lambda_n(p, q)$, $n\in\mathbb{Z}$, where $\lambda_n(p, q)$ is the eigenvalue close
to $\pi n$ for small $\|\mathcal{B}\|_{B(H)}$.
Thus, we can reformulate Theorem~\ref{polthmain} for this case.
\begin{theorem}\label{thDirac}
There exists $\varepsilon\in \big(0, 1/(12\pi)\big)$ such that, if
$\lambda_n(p_1, q_1)=\lambda_n(p_2, q_2)$ for all $n\in\mathbb{Z}$,
$\|p_m\|_{L^\infty(0, 1)}\leqslant \varepsilon/\sqrt{2}$,
$\|q_m\|_{L^\infty(0, 1)}\leqslant \varepsilon/\sqrt{2}$, $m=1, 2$, and
\begin{equation}\label{condsimDirac}
\begin{aligned}
\frac{1}{2}\Big|\int_0^1\Big(\big(p_2(x)&-p_1(x)\big)e^{i2\pi nx}
+\big(q_2(x)-q_1(x)\big)e^{-i2\pi nx}\Big)\,dx\Big| \\
&\geqslant (1-M)\big(\|p_2-p_1\|_{L^\infty(0, 1)}+\|q_2-q_1\|_{L^\infty(0, 1)}\big)
\end{aligned}
\end{equation}
for some $n\in\mathbb{Z}$, where $M$ has the form \eqref{polM},
then $p_1=p_2$, $q_1=q_2$ a.e. on $(0, 1)$. Moreover, the following estimates hold
\begin{equation}\label{polstabDirac}
\frac{\big|\lambda_n(p_1, q_1)-\lambda_n(p_2, q_2)\big|}{M+1}
\leqslant \|p_2-p_1\|_{L^\infty(0, 1)}+\|q_2-q_1\|_{L^\infty(0, 1)}\leqslant
\frac{\big|\lambda_n(p_1, q_1)-\lambda_n(p_2, q_2)\big|}{1-2M}.
\end{equation}
\end{theorem}

As in Section~\ref{sec5.2}, this theorem is not a direct corollary of
Theorem~\ref{polthmain}, but its proof follows the same lines, with
\eqref{polestBDirac} applied to the difference $\mathcal{B}_2-\mathcal{B}_1$
and \eqref{condsimDirac} in place of \eqref{polcondB}.

Previously, Malamud \cite{Malamud} proved an analog of the Hochstadt--Lieberman
theorem for the Dirac operator: one spectrum and the potentials on the interval
$(0, 1/2)$ uniquely determine the functions $p$ and $q$ on the whole interval
$[0, 1]$. Horv\'ath \cite{Horvath} established that, to recover the real-valued
continuous potential $p=q$ on the whole interval, one can use subsets of
eigenvalues from several spectra of Dirac problems together with partial knowledge
of the potential on a subinterval.
Del Rio and Gr\'ebert \cite{Delrio} considered the case where the potentials
are a priori known on $[a, 1]$ with $0\leqslant a<1$ and obtained that this together
with a part of two spectra determines the potentials $p$ and $q$ uniquely on $[0, 1]$.
Wei and Wei \cite{Wei} established uniqueness results for self-adjoint Dirac
operators with $p$, $q\in L^2(0, 1)$, showing that the potentials and a boundary
condition can be uniquely recovered from their values on a subinterval combined
with sufficiently dense partial spectral data (either one complete spectrum and a
subset of norming constants under local smoothness assumptions, or a subset
of pairs of eigenvalues and corresponding norming constants).

In contrast, our Theorem~\ref{thDirac} states that, provided condition~\eqref{condsimDirac}
holds and the essentially bounded complex-valued functions $p$ and $q$ are sufficiently
small, a single spectrum is sufficient to reconstruct them over the entire interval $[0, 1]$.
Furthermore, we establish local stability in both directions for this partial inverse
problem. To the best of our knowledge, no analogous results have been obtained previously.

\textbf{Acknowledgements}
The author is grateful to Maria Kuznetsova, Sergey Buterin, Natalia Uskova, and Ilya Krishtal for
stimulating discussions and valuable remarks.

\end{document}